%% file: main.tex
\pdfoutput=1

\documentclass[pdflatex,sn-mathphys-num]{sn-jnl}%

\usepackage{graphicx}%
\usepackage{multirow}%
\usepackage{amsmath,amssymb,amsfonts}%
\usepackage{amsthm}%
\usepackage{mathrsfs}%
\usepackage[title]{appendix}%
\usepackage{placeins}%
\usepackage{needspace}%
\usepackage{xcolor}%
\usepackage{textcomp}%
\usepackage{manyfoot}%
\usepackage{booktabs}%
\usepackage{algorithm}%
\usepackage{algorithmicx}%
\usepackage{algpseudocode}%
\usepackage{listings}%
\let\orcidlogo\relax%
\usepackage{orcidlink}%
\ifdefined\burl\else\DeclareRobustCommand{\burl}{\url}\fi%

\theoremstyle{thmstyleone}%
\newtheorem{theorem}{Theorem}%
\newtheorem{proposition}{Proposition}%
\newtheorem{corollary}{Corollary}%

\theoremstyle{thmstyletwo}%
\newtheorem{remark}{Remark}%

\theoremstyle{thmstylethree}%

\graphicspath{{figures/}}

\newif\ifreview
\reviewfalse

\newcounter{todoleft}

\AtEndDocument{\ifnum\value{todoleft}>0\PackageWarningNoLine{review}{\arabic{todoleft} TODO item(s) remain in this copy}\fi}

\ifreview
  \definecolor{GCblue}{HTML}{0072B2}
  \definecolor{GCpurpleBase}{HTML}{CC79A7}\colorlet{GCpurple}{GCpurpleBase!75!black}
  \definecolor{GCorangeBase}{HTML}{D55E00}\colorlet{GCorange}{GCorangeBase!85!black}
  \definecolor{BRgreenBase}{HTML}{009E73}\colorlet{BRgreen}{BRgreenBase!85!black}
  \definecolor{ACskyBase}{HTML}{56B4E9}\colorlet{ACsky}{ACskyBase!55!black}
\else
  \colorlet{GCblue}{black}\colorlet{GCpurple}{black}\colorlet{GCorange}{black}\colorlet{BRgreen}{black}\colorlet{ACsky}{black}
\fi

\DeclareRobustCommand{\ReviewTag}[1]{\ifreview\ifmmode\text{\normalfont\tiny[#1]}\else\textsuperscript{\normalfont\sffamily\tiny[#1]}\fi\fi}

\definecolor{GCdec}{HTML}{C0392B}

\newcommand{\bfe}{{\boldsymbol e}}

\newcommand{\bfr}{{\boldsymbol r}}
\newcommand{\bfU}{{\boldsymbol U}}

\newcommand{\bfA}{{\boldsymbol A}}

\newcommand{\bfI}{{\boldsymbol I}}

\newcommand{\bfP}{{\boldsymbol P}}

\begin{document}

\title[NINNs for Parabolic PDEs]{Finite Difference Based Numerics-Informed Neural Networks for the Heat Equation}

\author*[1]{\fnm{George} \sur{Chumbipuma}\orcid{https://orcid.org/0000-0001-9822-5563}}\email{george.chumbipuma@rice.edu}

\author[1]{\fnm{Adrian} \sur{Celaya}\orcid{https://orcid.org/0000-0003-0041-7239}}\email{aecelaya@google.com}

\author[1]{\fnm{Beatrice} \sur{Riviere}\orcid{https://orcid.org/0000-0003-4230-2528}}\email{riviere@rice.edu}

\affil[1]{\orgdiv{Department of Computational Applied Mathematics and Operations Research}, \orgname{Rice University}, \orgaddress{\street{6100 Main St}, \city{Houston}, \postcode{77005}, \state{TX}, \country{USA}}}

\abstract{A neural network method is analyzed for solving the time-dependent elliptic equations on Cartesian grids. The proposed method utilizes a pocket U-Net architecture and an objective function that minimizes the residual of the backward Euler finite difference method. Error bounds are derived that are optimal in the time step and mesh size if the optimizer error is controlled. Numerical results confirm the optimal rates for various grid sizes, appropriate time step sizes and two optimizers.  If training of the network occurs at a fraction of carefully selected time steps, the overall computational cost of the neural network method is reduced with no accuracy loss at the final time. 
}



\maketitle

\section{Introduction}

This work studies a numerics-informed neural network (NINN) method for the heat equation and analyzes its error. The method was proposed in \cite{celaya2024solutions} for elliptic and parabolic problems without error analysis. In addition, in \cite{celaya2024solutions},   the Dirichlet boundary condition is enforced through a weighted penalty term in the loss and the numerical results for the parabolic problem do not show convergence of the method on various grids and time step values. Our work addresses these gaps and improves upon the method. In particular, we impose the Dirichlet boundary condition exactly at the boundary nodes by a discrete lifting. We derive error bounds in a discrete $L^2$ norm that are consistent with error bounds obtained with the classical backward Euler finite difference method, and that depend on the achieved loss values. We apply the method to several test problems and show that computational rates are optimal. Another novel contribution is the numerical study of different training schedules in time.  If training the weights of the neural network occurs at carefully selected time steps, the computational cost of the method is reduced with no accuracy loss at the final time.

The literature of neural networks methods for solving partial differential equations has exponentially increased over the last five years or so. The class of physics-informed neural network (PINN) methods minimizes the residual of the PDE and the boundary data.  
 While PINNs  are not mesh aware, they require a large enough number of collocation points in the computation of the loss function. For PINNs that impose the boundary data through penalty terms, appropriate weighting of the boundary and interior losses can mitigate imbalances in their contributions to the training gradients~\cite{wang2021understanding}. Convergence of PINNs for elliptic equations has been shown in the $L^2$ norm~\cite{zeinhofer2024unified} or in the $H^1$ norm if a fractional norm is used for the boundary loss~\cite{bonito2025convergence}.
For linear second-order parabolic problems, including the heat equation,  
minimizers of a H\"older-regularized PINN loss are investigated in \cite{shin2020convergence}. Under certain assumptions on the network class, solution regularity, and sampling, these minimizers converge almost surely to the classical solution in $C^0$ as the number of random collocation points grows. If each minimizer also satisfies the initial and boundary conditions, convergence holds in $L^2(0,T;H^1)$~\cite{shin2020convergence}. The work \cite{deryck2022kolmogorov} proposes an $L^2$ error bound  averaged over random training sets for the  Kolmogorov equations, including the heat equation. The bound involves the interior, initial, and boundary training errors and a sampling term; one of its constants depends on the network, the others only on the coefficients and the final time. The bound requires enough random collocation points, a number that grows only polynomially in the dimension. %

The proposed NINN method differs from PINN formulation in three ways. Both input and output are grid functions defined on the Cartesian finite difference grid, not a point in space and time, namely $(x,y,t)$, and its function value.  The derivatives in the NINN objective function  are approximated by finite differences and not computed by automatic differentiation. The NINN loss is the sum of the squared residuals of the backward Euler finite difference scheme at one given time step. With full training, the same network is trained at each time step, starting from the weights and optimizer state of the previous time step. As a result, the NINN solution approximates the finite difference solution. Because of the use of Cartesian grids, we utilize
the pocket U-Net architecture for the neural network, which has been shown to be
computationally efficient for medical image segmentation tasks \cite{celaya2022pocketnet}.  

Numerics-informed neural networks include the discontinuous Galerkin-based NINN methods \cite{celaya2025learning,chawla2026} and the finite element-based NINN methods \cite{hong2026error}.
In \cite{celaya2025learning} several objective functions that are based on the classical interior penalty discontinuous Galerkin (DG) methods are formulated for elliptic equations. In \cite{chawla2026}, the DG NINN method is embedded into an operator learning approach to solve parametric steady-state PDEs.

NINN belongs to the class of self-supervised machine learning methods, which require no labeled data.  Neural networks trained on a discretized residual, without labeled solutions, have also been used for other problems.  In \cite{zhu2019physics}, convolutional encoder--decoder networks are trained with losses based on numerical spatial derivatives to obtain surrogate models for problems with random coefficients. PhyGeoNet~\cite{gao2021phygeonet} uses finite difference convolution kernels in the loss, imposes boundary conditions exactly through padding, and maps irregular domains to a reference grid. PhyCRNet~\cite{ren2022phycrnet} combines convolutional and recurrent layers to advance time-dependent solutions with a discretized residual loss. We also briefly mention the operator learning framework, which produces computationally efficient methods for solving many PDEs with a single trained network.   DeepONet~\cite{lu2021learning},  Fourier neural operator~\cite{li2020fourier}, neural operators~\cite{kovachki2023neural} and FEONet \cite{lee2025finite,hong2026error} are such examples.

An outline of the paper is as follows. Section~\ref{sec:method} defines the NINN method for the heat equation. Error estimates for the time-dependent problem are derived in Section~\ref{sec:error}, with a remark on the steady-state case. Numerical results for several test problems and different training schedules are shown in Section~\ref{sec:numer}. Conclusions follow.

\section{Numerical method}
\label{sec:method}

The model problem is the heat equation in an open domain $\Omega\subset\mathbb{R}^2$ over a time interval $[0,T]$.
The source $f$, the Dirichlet datum $g$, and the initial datum $u^0$ are assumed to be in $L^2(\Omega\times (0,T))$, 
$L^2(\partial\Omega\times (0,T))$ and $L^2(\Omega)$ respectively.
The solution $u$ satisfies
\begin{align}
\label{eq:parabolic}
    \begin{split}
    \frac{\partial u}{\partial t} - \Delta u &= f \quad \mbox{in}\quad  \Omega \times (0, T], \\
    u &= g \quad\mbox{on}\quad \partial \Omega \times [0, T], \\
    u(\cdot,0)  &= u^0 \quad\mbox{on}\quad \overline{\Omega}.
    \end{split}
\end{align}
For simplicity, we assume that $\Omega = (L_0,L_1)^2$. However, our method is valid for any domain $\Omega$ compatible with the classical finite-difference method. We discretize $\overline{\Omega}$ on a uniform Cartesian grid, with an integer $N\ge3$ denoting the number of grid points along each coordinate axis. The mesh size is $h = (L_1-L_0)/(N-1)$ and the grid nodes are
\begin{equation}\label{eq:gridnodes}
  x_i = y_i = L_0+ih,\quad \forall 0\leq i\leq N-1.
\end{equation}
We distinguish between interior and boundary index sets. The interior index set is denoted by $\mathcal{I}$ and
the boundary index set by $\partial\mathcal{I}$:
  \begin{align*}
    \mathcal{I} = &  \{(i,j):1\leq i,j\leq N-2\},
\\
    \partial\mathcal{I} = & \{(i,j)\in\{0,\ldots,N-1\}^2:i\in\{0,N-1\}\text{ or }j\in\{0,N-1\}\}.
  \end{align*}
The time-step size $\tau$ is set to $T/N_t$, where $N_t$ denotes the number of time steps. The discrete times are $t^n = n\tau$ for $n=0,1,\ldots,N_t$.
At each time $t^n$, grid functions $f^n$ and $g^n$ are defined by
\begin{align}
f_{i,j}^n & = f(x_i,y_j, t^n), \quad\forall (i,j) \in \mathcal{I},\label{eq:gridfg1}\\
g_{i,j}^n & = g(x_i,y_j, t^n),\quad\forall (i,j) \in \partial\mathcal{I};\quad
g_{i,j}^n = 0, \quad \forall (i,j) \in\mathcal{I}.\label{eq:gridfg2}
\end{align}
The discrete function $f^n$ is defined on interior grid nodes, whereas the discrete function $g^n$ is defined on all grid nodes and is zero on all interior grid nodes.

Given a solution $\hat u^{n-1}$ at time $t^{n-1}$, the NINN method learns a solution at the next time $t^{n}$ such that
\begin{equation}
\label{eq:lift}
  \hat u^{n} \;=\; g^{n} \;+\; M_{\mathrm{int}}\odot \mathcal{N}_{\theta}(\hat u^{n-1}),
\end{equation}
where $\mathcal{N}_\theta$ is a neural network with parameters $\theta$,
$M_{\mathrm{int}}$ is the interior mask (it is equal to $1$ on interior nodes and $0$ on boundary nodes) and $\odot$ denotes element-wise multiplication.
By construction, $\hat u^{n}=g^{n}$ on $\partial\mathcal{I}$ holds exactly, eliminating the need for soft boundary penalty terms.

\begin{figure}[htbp]
  \centering
  \includegraphics[width=\textwidth]{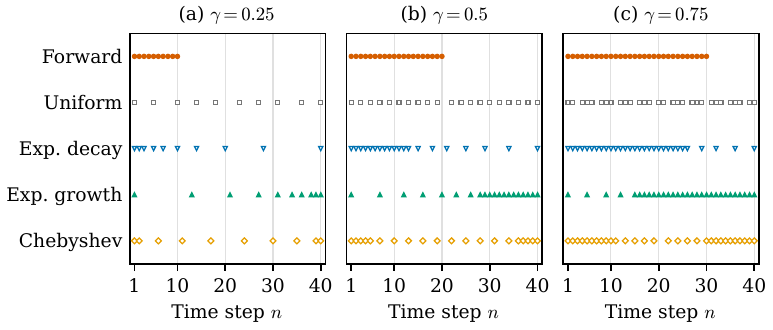}
  \caption{Training set $\mathcal{J}_\mathrm{train}$  for each training schedule at $\gamma=0.25$, $0.5$, and $0.75$
    for $N_t=40$. }
  \label{fig:training_schedule_structure}
\end{figure}

Let $\mathcal{J}_\mathrm{train}$ denote the set of time steps where training is performed. In this work, we consider two approaches:
\begin{itemize}
    \item[(i)] Full training: the weights $\theta$ of the neural network are updated at each time step. In this case, we have
    \begin{equation}\label{eq:app1}
    \mathcal{J}_\mathrm{train} = \{ 1, 2, \dots, N_t\}.
    \end{equation}
    \item[(ii)] Partial training: the weights $\theta$ are updated only at selected time steps, only at a fraction $0<\gamma < 1$ of the total number of time steps. We train at $N_\gamma=\lceil\gamma N_t\rceil$ distinct time steps.  
    \begin{equation}\label{eq:app2}
    \mathcal{J}_\mathrm{train} \subsetneq \{ 1, 2, \dots, N_t\}.
    \end{equation}
   The spacing schedule will follow one of the following five choices. 
    \begin{itemize}
     \item \textbf{Forward}: train the first $N_\gamma$ steps, $\mathcal{J}_\mathrm{train}=\{1,\dots,N_\gamma\}$; the remaining steps utilize the network with the frozen weights obtained at step $N_\gamma$. This is the strategy of training a network on the first steps and then using it as a surrogate. 
  \item \textbf{Uniform}: train $N_\gamma$ steps equally spaced across $\{1,\dots,N_t\}$ before rounding. For $N_\gamma\ge2$ they include steps $1$ and $N_t$.
  \item \textbf{Exponential decay}: train more densely at early steps, sparsely at late steps, following an exponential decay. For any $0\leq m\leq N_\gamma-1$, the training step is $1+(N_t-1) s(m/(N_\gamma-1))$, with 
  $s(\xi)=(\mathrm{e}^{3\xi}-1)/(\mathrm{e}^{3}-1)$. The slope of $s$ grows by the factor $\mathrm{e}^{3}\approx20$ from $\xi=0$ to $\xi=1$, and with $N_\gamma$ trained steps, before rounding, the spacing between the last two training steps is $\mathrm{e}^{3 (N_\gamma-2)/(N_\gamma-1)}$ times larger than the spacing between the first two training steps. 
  \item \textbf{Exponential growth}: train sparsely at early steps, densely at late steps, following exponential growth: it corresponds to the mirror image of exponential decay, $\mathcal{J}_\mathrm{train}=\{N_t+1-n : n\in\mathcal{J}_\mathrm{train}^{\mathrm{decay}}\}$.
  \item\textbf{Chebyshev}: train more densely near the initial and final times. For any $0\leq m\leq N_\gamma-1$, the training step is $1+(N_t-1) s(m/(N_\gamma-1))$, with 
  $s(\xi)=\big(1-\cos(\pi\xi)\big)/2$, the Chebyshev--Gauss--Lobatto points mapped to $[1,N_t]$~\cite{trefethen2000spectral}. 
  Before rounding, the spacing between training steps is the largest in the middle of the time interval, and it is at most $\pi(N_t-1)/(2(N_\gamma-1))$.
\end{itemize}
Retraining a network only at a fraction of the time steps of a time-dependent computation was done in an ice-flow computational model~\cite{jouvet2023iceflow}, where training occurred at every time step during an initial period, then every ten steps afterward.
Fig.~\ref{fig:training_schedule_structure} illustrates the  set $\mathcal{J}_\mathrm{train}$ for the case $N_t = 40$ for the five schedules above with different fractions  $\gamma=0.25$, $0.5$, and $0.75$.
\end{itemize}

At the discrete time $t^n$ when training occurs, we solve the minimization problem:
\[
\theta^\ast \in \operatorname*{arg\,min}_{\theta}\, \mathcal{L}^n\big(\hat u^n(\theta)\big),
\]
where, for any grid function $\hat u$, the loss function is defined by
\begin{align}
  \mathcal{L}^{n}(\hat u)
  = &
  \sum_{(i,j)\in\mathcal{I}}
\left(
\hat u_{i,j} - \hat u^{n-1}_{i,j} - \tau f^{n}_{i,j} -\tau (K_{\Delta} * \hat u)_{i,j}
\right)^2.
  \label{eq:ninn_be_loss}
\end{align}
Here, $K_{\Delta} * \hat u$ is the result of
the convolution operation with the 5-point stencil kernel
\[
K_{\Delta} = \frac{1}{h^2}\begin{bmatrix}0&1&0\\1&-4&1\\0&1&0\end{bmatrix}.
\]

Algorithm~\ref{algo} describes the NINN method for both full and partial training approaches. At a trained time step $n$, $k$ denotes the number of optimizer iterations and $M_n$ denotes the maximum number of iterations, with $M_1=4M$ and $M_n=M$ for $n\ge2$, for a user-specified $M>0$.  

\begin{algorithm}[htbp]
\begin{algorithmic}[1]
\State Initialize $\hat u^0$ as the grid function associated with the initial condition $u^0$
\State Randomly initialize weights of neural network $\mathcal{N}_{\theta}$
\State Set maximum iterations $M$
\For{$n=1,\dots,N_t$}
\State Compute grid functions $f^n$ and $g^n$ as in~\eqref{eq:gridfg1}--\eqref{eq:gridfg2}
\If{$n\notin \mathcal{J}_\mathrm{train}$}
\State Forward pass: $w=\mathcal{N}_\theta(\hat u^{n-1})$
\State Lift boundary datum: $\hat u^n = g^n + M_\mathrm{int} \odot w$
\EndIf
\If{$n\in \mathcal{J}_\mathrm{train}$}
\State Initialize iteration counter: $k \leftarrow 0$
\State Initialize the smallest recorded loss: $\ell^n \leftarrow \infty$
\While{stopping criterion not satisfied}
\State Get network prediction: $w=\mathcal{N}_\theta(\hat u^{n-1})$
\State Lift boundary datum: $\hat u^{n,k} = g^n + M_\mathrm{int} \odot w$
\State Compute loss: $\ell^{n,k} \gets \mathcal{L}^n(\hat u^{n,k})$
\If{$\ell^{n,k} < \ell^n$}
\State Save best prediction: $\hat{u}^{n} \gets \hat{u}^{n,k}$
\State Update smallest loss value: $\ell^n \gets \ell^{n,k}$
\State Save the current weights $\theta$ and the optimizer state
\EndIf
\State Update $\theta$ using backpropagation on $\ell^{n,k}$
\State Update iteration counter: $k \leftarrow k + 1$
\EndWhile
\State Evaluate the loss of the last updated weights
\If{it is smaller than $\ell^n$}
\State Save these weights and the optimizer state
\State Save their prediction and their loss
\EndIf
\State Restore the saved weights and optimizer state for the next time step
\EndIf
\EndFor
\end{algorithmic}
\caption{NINN method for solving~\eqref{eq:parabolic}}
\label{algo}
\end{algorithm}

We consider two optimizers: Adam~\cite{adam}
and SOAP~\cite{vyas2025soap}. The setup for Adam is as follows: decay rates $\beta=(0.9,0.999)$ of the moment estimates, a constant learning rate $3\times10^{-5}$, weight decay $10^{-7}$, 
and $M=1000$. 
The setup for SOAP is as follows: 
$\beta=(0.95,0.95)$, decoupled weight decay $10^{-7}$, a preconditioner recomputed every $10$ iterations, and $M=500$. Its learning rate follows a cosine schedule within each time step~\cite{loshchilov2016sgdr}: the rate is $10^{-5}\,(1+\cos(\pi k/M_n))/2$.  %

The network $\mathcal{N}_\theta$ is a nonlinear function of its input and maps an $N\times N$ grid function to an $N\times N$ grid function. Its architecture is the pocket U-Net adapted from~\cite{celaya2025learning}. The architecture has been shown to give accurate image segmentations with fewer learned weights~\cite{celaya2022pocketnet}. 
 The U-Net consists of an encoder, a bottleneck, and a decoder~\cite{unet}. The encoder has $d$ convolutional blocks; the first is applied to the input directly, and each block is followed by $2\times2$ max pooling. The bottleneck is one convolutional block at the coarsest resolution. The decoder has $d$ convolutional blocks; each upsamples the coarser features bilinearly to the size of the matching encoder output, concatenates the two along the channel dimension (a skip connection), and applies the block to the $64$ channels. A final $1\times 1$ convolution gives the output. Each convolutional block consists of two successive convolutions with kernel size $5\times 5$ and constant channel width $32$. All $5\times 5$ convolutions use zero padding of width $2\times 2$. 

The depth $d$ of the pocket U-Net grows with the mesh resolution as $d=\lceil\log_2(N/6)\rceil$~\cite{celaya2025learning}.  The number of weights of $\mathcal{N}_\theta$ is $410{,}881$, $539{,}009$, $667{,}137$ and $795{,}265$ for a grid $32\times 32$, $64\times 64$, $128\times 128$ and $256\times 256$ respectively. In Section~\ref{sec:training_schedules} a second input channel, $\tau f^n$ (see \eqref{eq:gridfg1}),   is added, which amounts to an additional $800$ weights to the first convolution. All other layers are unchanged. Network weights start from Glorot-uniform values~\cite{glorot2010understanding} with zero biases. Unless stated otherwise, neural-network computations use single precision (float32) on a graphics processing unit (GPU).

\FloatBarrier
\section{Error analysis}
\label{sec:error}

We prove error bounds with respect to the discrete $L^2$ norm defined below
\begin{equation}\label{eq:discnorm}
\Vert v \Vert_{2,h} = \Big( \sum_{(i,j)\in\mathcal{I}\cup\partial\mathcal{I}} h^2 v_{i,j}^2\Big)^{1/2}.
\end{equation}

We derive error bounds by comparing the NINN solution $\hat u^n$ to the discrete solution of~\eqref{eq:parabolic} obtained with the finite difference and backward Euler  (FD-BE) method, denoted by $u_h^n$. 
The FD-BE scheme uses the five-point Laplacian $K_\Delta$ of Section~\ref{sec:method} and the grid function $f^n$:
\begingroup\color{GCpurple}
\begin{gather}
\frac{u_{h,i,j}^n-u_{h,i,j}^{n-1}}{\tau}
 -(K_\Delta*u_h^n)_{i,j}=f_{i,j}^n,
 \qquad (i,j)\in\mathcal{I},\quad 1\le n\le N_t,
\label{eq:FDmet1}\\
u_h^n=g^n\quad\hbox{on }\partial\mathcal{I},\qquad
u_{h,i,j}^0=\hat u_{i,j}^0=u^0(x_i,y_j)
 \quad (i,j)\in\mathcal{I}\cup\partial\mathcal{I}.
 \label{eq:FDmet2}
\end{gather}
\endgroup

We write with the triangle inequality
\begin{equation}\label{eq:errorti}
\Vert u(\cdot,t^n) - \hat u^n \Vert_{2,h}
\leq \Vert u(\cdot,t^n) - u_h^n \Vert_{2,h}
+ \Vert u_h^n - \hat u^n \Vert_{2,h}.
\end{equation}

We assume that the exact solution to~\eqref{eq:parabolic} is regular enough, namely $u \in C^2([0,T],C^4(\overline{\Omega}))$,
to ensure that the finite difference discretization error is optimal with respect to the time step and mesh size (see~\cite[Chapter~5, Theorem~5.2]{arnold2018})
\begin{equation}\label{eq:errorFD}
\Vert u(\cdot,t^n) - u_h^n \Vert_{2,h} \leq C
(\tau + h^2).
\end{equation}
The constant $C$ is independent of $h$ and $\tau$ but depends on  the exact solution. 
 In order to control the error between exact and NINN solutions,~\eqref{eq:errorti} and~\eqref{eq:errorFD} imply that it suffices to bound the difference $u_h^n - \hat u^n$.

We introduce additional notation to facilitate the error analysis. Assuming the interior grid points are ordered, we denote by $\bfU^n$ and $\hat\bfU^n$ the vectors of the interior values of the grid functions $u_h^n$ and $\hat u^n$, and define the error vector by
\[
\bfe^n = \bfU^n - \hat \bfU^n.
\]
We also denote by $\bfr^n$ the residual vector with components $\hat u_{i,j}^n-\hat u_{i,j}^{n-1}-\tau f_{i,j}^n -\tau (K_\Delta \ast \hat u^n)_{i,j}$, ordered in the same manner as the interior grid points. Let $\Vert \cdot\Vert_2$ denote the usual $\ell^2$ norm. With~\eqref{eq:ninn_be_loss}, we have
\begin{equation}\label{eq:lossresd}
\mathcal{L}^{n}(\hat u^n) = \Vert \bfr^n\Vert_2^2.
\end{equation}
We now prove error bounds between the NINN solution $\hat u^n$ and the finite difference solution $u_h^n$.
\begin{theorem}
The following error bounds hold for $1\le n\leq N_t$:
\begin{equation}\label{eq:bd1}
\Vert \bfe^{n}\Vert_2
\leq \sum_{k=1}^{n} \Vert \bfr^k\Vert_2,
\end{equation}
and
\begin{equation}\label{eq:bd2}
\Vert u_h^{n} - \hat u^{n}\Vert_{2,h}
\leq h \sum_{k=1}^{n} \Vert \bfr^k \Vert_2.
\end{equation}
\end{theorem}
\begin{proof}

First, we note that the second bound~\eqref{eq:bd2} follows trivially from~\eqref{eq:bd1}, by using the fact that $\Vert u_h^n - \hat u^n \Vert_{2,h} = h \Vert \bfe^n \Vert_2$.
To prove~\eqref{eq:bd1}, we observe that the following error equations hold:
\[
(\bfI+\tau\bfA) \bfe^n = \bfe^{n-1}-\bfr^n,
\]
where $\bfI$ is the identity matrix of size $(N-2)^2\times (N-2)^2$ and $\bfA$ is the finite difference matrix associated to the five-point stencil for discretizing the operator $-\Delta u$. For any $\tau>0$, the matrix $\bfI+\tau\bfA$ is symmetric positive definite \cite{leveque2007finite}, and thus invertible. Denoting
\[
\bfP = (\bfI+\tau\bfA)^{-1},
\]
and since $\bfe^0 = {\bf 0}$, we can write
\begin{equation}
\Vert \bfe^n\Vert_2 \leq \sum_{k=1}^n
\Vert \bfP\Vert_2^{n-k+1} \Vert \bfr^k\Vert_2.
\label{eq:inter1}
\end{equation}
With $\sigma(\bfA)$ denoting the spectrum of $\bfA$ and $\mu_{\min}(\bfA)$ denoting the smallest eigenvalue, we observe that
\begin{equation}\label{eq:inter2}
\Vert \bfP\Vert_2 = \max_{\mu \in \sigma(\bfA)} \frac{1}{1+\tau \mu} = \frac{1}{1+\tau \mu_{\min}(\bfA)} < 1.
\end{equation}
Combining~\eqref{eq:inter1} with~\eqref{eq:inter2} yields the desired result.
\end{proof}
As an immediate consequence of~\eqref{eq:errorFD} and~\eqref{eq:bd2}, we obtain the following error bound.
\begin{proposition}\label{lem:total_error}
With the same constant $C$ as in~\eqref{eq:errorFD}, for $1\le n\le N_t$,
\[
\Vert u(\cdot,t^{n})-\hat u^{n} \Vert_{2,h} \leq
C (\tau + h^2) + h \sum_{k=1}^n \Vert \bfr^k \Vert_2.
\]
\end{proposition}
Therefore, with~\eqref{eq:lossresd}, we obtain the immediate corollary if the achieved loss values are controlled.
\begin{corollary}
Fix $\varepsilon>0$ and $1\le n\le N_t$. Assume that at every step $k$, with $1\le k\le n$, whether or not training is performed at that step, the residual loss of the NINN solution $\hat u^k$ satisfies $\mathcal{L}^k(\hat u^k)\le\varepsilon^2$. This loss is evaluated with the weights that produce $\hat u^k$ and with the previous prediction $\hat u^{k-1}$ in~\eqref{eq:ninn_be_loss}; at an untrained step, the network is reused without updating its weights.
Then, with the same constant $C$ as in~\eqref{eq:errorFD}, we have
\begin{equation}\label{eq:final}
\Vert u(\cdot,t^{n})-\hat u^{n} \Vert_{2,h} \leq
C (\tau + h^2) + h n\varepsilon.
\end{equation}
\end{corollary}

\begin{remark}[steady-state problem]
The NINN method has been applied to steady-state elliptic equations in~\cite{celaya2024solutions}, but no error analysis is provided. Following a similar but simpler argument than the one presented above, it is easy to show that, for $h\le 1$, the NINN solution $\hat u_h$ satisfies the following error bound:
\[
\Vert u -\hat u_h \Vert_{2,h} \leq C h^2
+ C'\sqrt{\mathcal{L}},
\]
where $u$ is the solution of the steady-state problem, $C$ and $C'$ are positive constants independent of $h$, and $\mathcal{L}$ is the loss value defined in \cite{celaya2024solutions}.

\end{remark}

\section{Numerical \texorpdfstring{results}{results}}
\label{sec:numer}

We first define three test problems and report the errors of the classical FD-BE method in Section~\ref{sec:fd_be_baseline}. We then show the errors for the NINN solutions with full training 
in Sections~\ref{sec:ninnfullres1}--\ref{sec:ninnfullres3},
and for the PINN solutions in Section~\ref{sec:pinn_baseline}.
We finally study partial training schedules and the method's wall-clock times in Section~\ref{sec:training_schedules}.
In all examples, the computational domain is $\Omega = (0,1)^2$ and the final time is $T=1$.

We consider three exact solutions, from which we compute the source $f$, the boundary data $g$, and the initial data $u^0$.
\begin{align}
    \mbox{Example 1:}\, & u(x,y,t) = \cos(t) \left(\sin(\pi x) \sin(\pi y) + 0.1 \sin(10 \pi x) \sin(10 \pi y)\right),
    \label{eq:ex1_multiscale_trigo}\\
    \mbox{Example 2:}\, & u(x,y,t)=\exp\left(-200\left((x-(0.5+0.2 t))^2+(y-(0.5+0.2 t))^2\right)\right), \label{eq:ex2_gaussian_moving}\\
    \mbox{Example 3:}\, & u(x,y,t) = \mathrm{e}^{-t} \sin(\nu\pi x)\sin(\nu\pi y), \quad \nu=1,4.\label{eq:ex3_sinpi_exp_omega}  
\end{align}
We use two choices of the time step: $\tau=h$, and $\tau\propto h^2$, by which we mean $N_t=10\,((N-1)/32)^2$, that is, $\tau=102.4\,h^2$. 
We compute at the final time $t=T$, the errors between exact and numerical solutions in the discrete $L^2$ norm, $\Vert \cdot\Vert_{2,h}$, and in the $L^\infty$ norm defined by
\begin{equation}\label{eq:discnorminf}
\Vert v \Vert_{L^{\infty}} = \max_{(i,j)\in\mathcal{I}\cup\partial\mathcal{I}} \vert v_{i,j}\vert.
\end{equation}
The computational rates are obtained by the usual formula, $\log(E_h/E_{h/2})/\log(2)$ for an error $E_h$ computed on a grid of size $h$. We denote by $p(L^2)$ and $p(L^\infty)$ the computed rates for the $L^2$ and $L^\infty$ norms, respectively. All neural-network simulations are run for six seeds ($42$--$47$) and the tables show the medians.

\subsection{Classical FD-BE baseline}
\label{sec:fd_be_baseline}

As a baseline, we compute the errors obtained with the classical FD-BE method defined by \eqref{eq:FDmet1}-\eqref{eq:FDmet2}. We verify that the scheme converges with $\mathcal{O}(\tau+h^2)$ accuracy. Appendix~\ref{app:fd} contains the results at the final time.
Tables~\ref{tab:fd_be_example1_quadratic}--\ref{tab:fd_be_example3_nu4_quadratic} show that 
with $\tau\propto h^2$, the observed rates are close to $2$ in both norms. With $\tau=h$,  Tables~\ref{tab:fd_be_example1_linear}--\ref{tab:fd_be_example3_nu4_linear} show that the $L^2$ rates decrease with refinement on Example~1 and on Example~3 with $\nu=1$, to $1.76$ and $1.16$ between $h=1/128$ and $h=1/256$, as the time error contributes more to the total error on the finer meshes. The rates remain near $2$ for Example~2 and Example~3 with $\nu=4$, where spatial error still dominates. In all eight tables, the FD-BE errors decrease with every uniform grid refinement. 

\subsection{Numerical convergence of NINN: \texorpdfstring{Example}{Example} 1}
\label{sec:ninnfullres1}

\begin{figure}[htbp]
  \centering%
  \includegraphics[width=\textwidth]{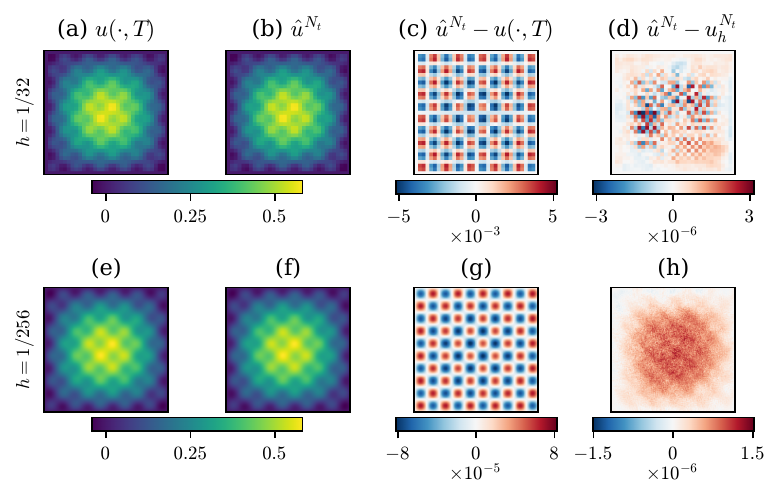}
  \caption{Example 1 at the final time $T=1$, with $\tau\propto h^2$: $h=1/32$ and $N_t=10$ ((a)--(d)), $h=1/256$ and $N_t=640$ ((e)--(h)). From left to right: the exact solution $u(\cdot,T)$ of~\eqref{eq:ex1_multiscale_trigo}, the NINN solution $\hat u^{N_t}$, the NINN error $\hat u^{N_t}-u(\cdot,T)$, and the pointwise difference between the NINN and FD-BE solutions, $\hat u^{N_t}-u_h^{N_t}$.}
  \label{fig:multiscale}
\end{figure}

We first show the NINN solution, the exact solution, and their pointwise differences on two meshes $(h=1/32, 1/256)$ in Fig.~\ref{fig:multiscale}.  The NINN solution is obtained with the SOAP optimizer and seed $42$. The corresponding $L^2$ error is $2.34\times10^{-3}$ at $h=1/32$ and $3.47\times10^{-5}$ at $h=1/256$. We note that the $L^2$ errors for the other five seeds are within $0.01\%$ of these values at $h=1/32$ and within $1\%$ at $h=1/256$.

Next, we perform a convergence study by varying the grid size $h=1/32$, $1/64$, $1/128$, $1/256$. For the choice $\tau=h$, Table~\ref{tab:ninn_be_sinpi_multiscale_cos_linear} displays the errors, the numerical rates, and the achieved loss value at the final time.
With the SOAP optimizer and all six seeds, every $L^2$ error is within $0.8\%$ of the FD-BE error on every mesh.
With the Adam optimizer and all six seeds, the NINN $L^2$ errors are within $0.2\%$ on the two coarsest meshes and within $4.9\%$ at $h=1/128$.  At $h=1/256$ the errors
are $0.82$ to $1.10$ times the FD-BE values, which yields a median $0.93$ times the FD-BE error and a numerical rate of  $1.88$ against $1.76$ for FD-BE. The expected theoretical rate is $1$.
We note that the final achieved loss is smaller than the $L^\infty$ error on all meshes except the finest one.

\begin{table}[htbp]
  \centering%
  \caption{NINN errors at the final time, observed rates and final loss for Example 1,~\eqref{eq:ex1_multiscale_trigo}, with $\tau = h$. Medians over six seeds.}
  \label{tab:ninn_be_sinpi_multiscale_cos_linear}
  \setlength{\tabcolsep}{4.5pt}
  \begin{tabular}{@{}lcccccc@{}}
    \toprule
    $h$ & $N_t$ & $L^2$ Error & $L^\infty$ Error
    & $p(L^2)$ & $p(L^\infty)$ & Final Loss  \\
    \midrule
    \input{tables/ninn_be_example1_linear_rows.tex}
  \end{tabular}
\end{table}

Next, we repeat the convergence study above with the choice $\tau =102.4 h^2$. Results are displayed in Table~\ref{tab:ninn_be_sinpi_multiscale_cos}. In this case, optimal convergence rates of roughly $2$ are obtained for the NINN solution with Adam or SOAP optimizers. The $L^2$ errors obtained with any seed with SOAP is within $0.5\%$ of the FD-BE error on every mesh whereas those obtained with any seed with Adam are within $5.8\%$. The final loss values obtained with SOAP are smaller than those obtained with Adam, except on the finest mesh. 

\begin{table}[htbp]
  \begingroup\color{GCpurple}
  \centering%
  \caption{NINN  errors at final time,  observed rates and final loss for Example 1,~\eqref{eq:ex1_multiscale_trigo}, with $\tau \propto h^2$. Medians over six seeds.}
  \label{tab:ninn_be_sinpi_multiscale_cos}
  \setlength{\tabcolsep}{4.5pt}
  \begin{tabular}{@{}lcccccc@{}}
    \toprule
    $h$ & $N_t$ & $L^2$ Error & $L^\infty$ Error
    & $p(L^2)$ & $p(L^\infty)$ & Final Loss  \\
    \midrule
    \input{tables/ninn_be_example1_quadratic_rows.tex}
  \end{tabular}
  \endgroup
\end{table}

\begin{figure}[htbp]
  \centering%
  \includegraphics[width=\textwidth]{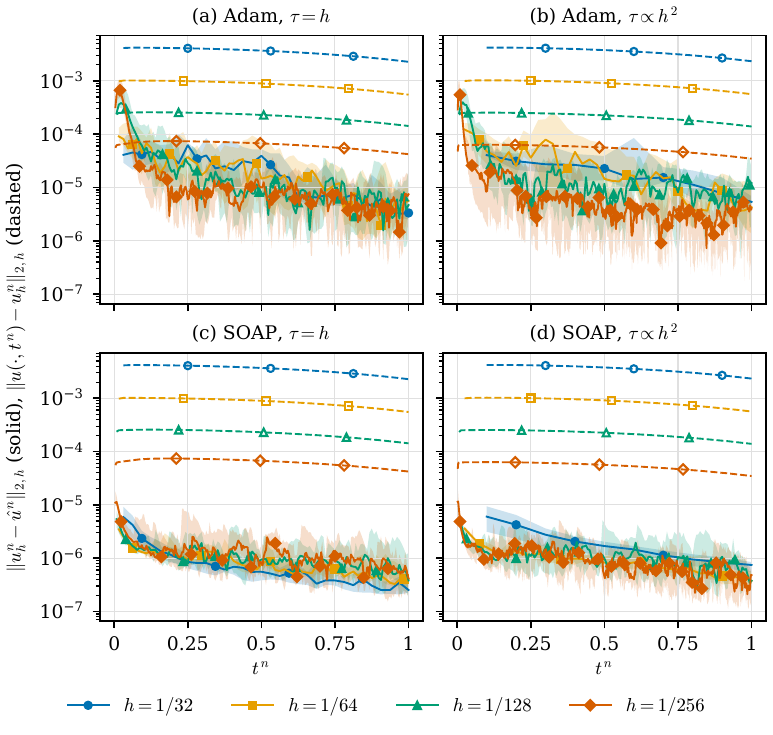}
  \caption{Example 1: Plots of the difference $\delta_n$ between the NINN and the FD-BE solution (solid lines) and of the FD-BE error (dashed lines) as a function of time. The solid lines are the medians over six seeds, and the shaded regions correspond to the range of values.  Optimizers are Adam ((a), (b)) and SOAP ((c),  (d)). Time step value is $\tau=h$ ((a), (c)) and $\tau\approx h^2$ ((b), (d)).}
  \label{fig:ex1_gap_abs}
\end{figure}

While the tables show the errors at the final time, the behavior of the NINN solution over the whole time interval is shown in Fig.~\ref{fig:ex1_gap_abs}. The FD-BE error $\Vert u(\cdot,t^n)-u_h^n\Vert_{2,h}$ and the distance $\delta_n = \Vert u_h^n-\hat u^n\Vert_{2,h}$ are plotted over all time steps in the time interval for both optimizers and choices $\tau=h$ and $\tau\approx h^2$. We observe that the SOAP optimizer produces a NINN solution that is about an order of magnitude closer to the FD-BE solution than the Adam solution. We also notice that the grid size has little impact on the distance $\delta_n$; this impact is minimal for the SOAP NINN solution. For $t^n\geq 0.1$ the median over the seeds varies in time between $7\times10^{-7}$ and $8\times10^{-5}$ for Adam and between $2\times10^{-7}$ and $6\times10^{-6}$ for SOAP, with overlapping ranges on all meshes.

\begin{figure}[htbp]
  \centering%
  \includegraphics[width=\textwidth]{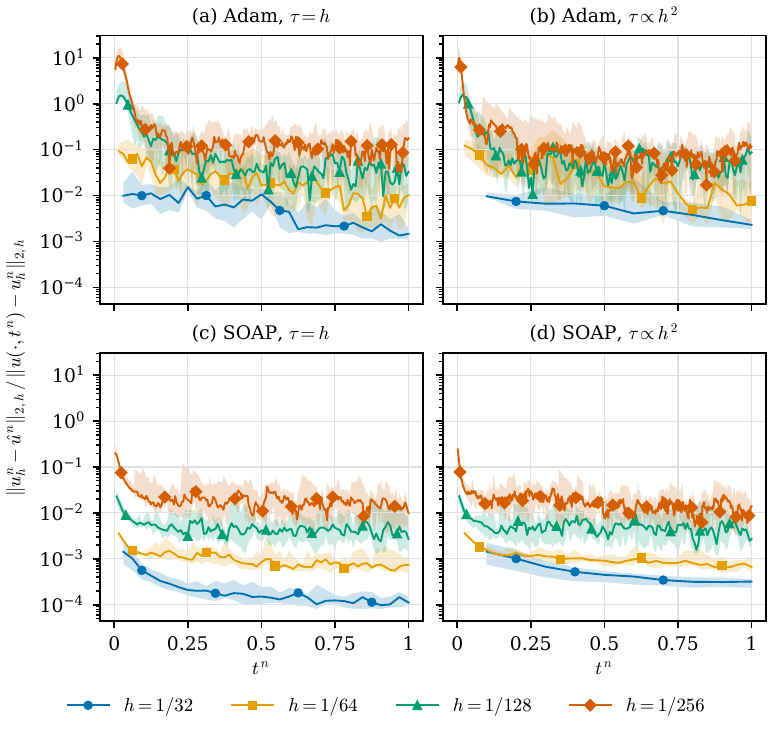}
  \caption{Example 1: Plots of the ratio between $\delta_n$ and the  FD-BE error.  The solid lines are the medians over six seeds, and the shaded regions correspond to the range of values. Optimizers are Adam ((a), (b)) and SOAP  ((c),  (d)). Time step value is $\tau=h$  ((a), (c)) and $\tau\approx h^2$  ((b), (d)).}
  \label{fig:ex1_gap}
\end{figure}

We note that the distance $\delta_n$ is in general smaller than the FD-BE error.  Fig.~\ref{fig:ex1_gap} plots the ratio $\delta_n/\Vert u(\cdot,t^n)-u_h^n\Vert_{2,h}$ over all time steps.  With the SOAP optimizer, the ratios are smaller than with the Adam optimizer. Overall the ratios increase as the meshes are refined. 
With the SOAP optimizer, the median ratio over the six seeds remains below $0.04$ for $t^n\geq 0.1$ on every mesh (below $0.12$ for every seed) and is below $0.015$ at $t^n=T$. With the Adam optimizer, the ratio for every seed stays below $0.27$ for $h\geq 1/64$. On the two finest meshes, during the first few time steps, the median of the ratio reaches about $1.5$ for $h=1/128$ and about $10$ for $h=1/256$. The ratio then decreases to values between $0.03$ and $0.18$ for $t=T$. 
More Adam iterations per time step help lower the ratios. For instance,  in a simulation with seeds $42$--$44$ and with  $M=2000$ instead of $M=1000$, the maximum of the ratios across all time steps decreased from $1.28$--$1.65$ to $0.30$--$0.59$ at $h=1/128$ (both choices of $\tau$) and from $11.3$--$16.7$ to $2.5$--$3.7$ at $h=1/256$ ($\tau=h$).

\subsection{Numerical convergence of NINN: \texorpdfstring{Example}{Example} 2}
\label{sec:ninnfullres2}

We carry out the same convergence study described in the previous section for Example 2.  Table~\ref{tab:ninn_be_gaussian_moving_linear}
and Table~\ref{tab:ninn_be_gaussian_moving} display the
numerical errors, rates and final loss values for $\tau=h$ and $\tau\approx h^2$ respectively. 

\begin{table}[htbp]
  \centering%
  \caption{NINN  errors at final time, observed rates, and final loss for Example 2,~\eqref{eq:ex2_gaussian_moving}, with $\tau = h$. Medians over six seeds.}
  \label{tab:ninn_be_gaussian_moving_linear}
  \setlength{\tabcolsep}{4.5pt}
  \begin{tabular}{@{}lcccccc@{}}
    \toprule
    $h$ & $N_t$ & $L^2$ Error & $L^\infty$ Error
    & $p(L^2)$ & $p(L^\infty)$ & Final Loss \\
    \midrule
    \input{tables/ninn_be_example2_linear_rows.tex}
  \end{tabular}
\end{table}

\begin{table}[htbp]
  \begingroup\color{GCpurple}
  \centering%
  \caption{NINN errors at final time, observed rates and final loss for Example 2,~\eqref{eq:ex2_gaussian_moving}, with $\tau \propto h^2$. Medians over six seeds.}
  \label{tab:ninn_be_gaussian_moving}
  \setlength{\tabcolsep}{4.5pt}
  \begin{tabular}{@{}lcccccc@{}}
    \toprule
    $h$ & $N_t$ & $L^2$ Error & $L^\infty$ Error
    & $p(L^2)$ & $p(L^\infty)$ & Final Loss  \\
    \midrule
    \input{tables/ninn_be_example2_quadratic_rows.tex}
  \end{tabular}
  \endgroup
\end{table}

With both optimizer configurations and both choices of $\tau$, the median NINN $L^2$ error is within $0.7\%$ of the FD-BE error on every mesh, and the $L^2$ rates are optimal and within $0.011$ of the FD-BE rates. With the SOAP optimizer, the simulations for each seed produce an $L^2$ error that is within $0.5\%$ of the FD-BE error on every mesh. With the Adam optimizer, the results for each seed are within $2\%$ of the FD-BE error for grid sizes up to $h=1/128$; at $h=1/256$ they range from $0.99$ to $1.03$ times the FD-BE error with both choices of $\tau$.

\subsection{Numerical convergence of NINN: \texorpdfstring{Example}{Example} 3}
\label{sec:ninnfullres3}

We again perform a convergence study of NINN for Example 3 with the choice $\nu=4$. The case $\tau=h$ is shown in Table~\ref{tab:ninn_be_sinpi_exp_omega_nu4_linear} whereas the case $\tau\approx h^2$ is shown in Table~\ref{tab:ninn_be_sinpi_exp_omega_nu4}. With the SOAP optimizer, the $L^2$ errors for each seed are within $1.2\%$ of the FD-BE errors on every mesh, and the $L^2$ rates are optimal, with values within $0.01$ of the rates obtained with the FD-BE method. The choice of Adam optimizer also yields optimal rates, with comparable errors. The results for the case $\nu=1$ are in Appendix~\ref{app:ninn}. There, the SOAP optimizer again yields optimal rates, whereas the Adam optimizer yields a smaller $L^2$ rate between $h=1/128$ and $h=1/256$: $0.92$ for $\tau=h$ and $1.47$ for $\tau\approx h^2$, against $1.16$ and $2.00$ for the FD-BE method.

\begin{table}[htbp]
  \centering%
  \caption{NINN  errors at final time, observed rates and final loss for Example 3,~\eqref{eq:ex3_sinpi_exp_omega}, with $\nu=4$ and $\tau = h$. Medians over six seeds.}
  \label{tab:ninn_be_sinpi_exp_omega_nu4_linear}
  \setlength{\tabcolsep}{4.5pt}
  \begin{tabular}{@{}lcccccc@{}}
    \toprule
    $h$ & $N_t$ & $L^2$ Error & $L^\infty$ Error
    & $p(L^2)$ & $p(L^\infty)$ & Final Loss  \\
    \midrule
    \input{tables/ninn_be_example3_nu4_linear_rows.tex}
  \end{tabular}
\end{table}

\begin{table}[htbp]
  \centering%
  \caption{NINN  errors at final time, observed rates, and final loss for Example 3,~\eqref{eq:ex3_sinpi_exp_omega}, with $\nu=4$ and $\tau\approx h^2$. Medians over six seeds.}
  \label{tab:ninn_be_sinpi_exp_omega_nu4}
  \setlength{\tabcolsep}{4.5pt}
  \begin{tabular}{@{}lcccccc@{}}
    \toprule
    $h$ & $N_t$ & $L^2$ Error & $L^\infty$ Error
    & $p(L^2)$ & $p(L^\infty)$ & Final Loss  \\
    \midrule
    \input{tables/ninn_be_example3_nu4_quadratic_rows.tex}
  \end{tabular}
\end{table}

\subsection{Comparison with PINN}
\label{sec:pinn_baseline}

For comparison, we apply a PINN with boundary lift to solve Examples~1--3. The PINN is a fully connected network $\Psi_{\tilde{\theta}}$ (with parameters $\tilde \theta$) over the space--time domain with $8$ hidden layers of width $192$ and $\tanh$ activations. This yields $260{,}353$ parameters; their initialization follows Glorot-uniform values~\cite{glorot2010understanding}.

Because boundary and initial conditions are strongly imposed in the NINN solution, we propose to
mitigate the issue of weakly imposing the Dirichlet boundary and initial conditions via loss terms by using a lift function. 
 We utilize the Coons interpolant~\cite{gordon1973construction,lagaris1998artificial} $B:\overline{\Omega}\times [0,T]\to \mathbb{R}$
 defined by
\begin{align}\label{eq:pinn_coons}
B(x,y,t) ={}& (1-x)\,g(0,y,t) + x\,g(1,y,t) + (1-y)\,g(x,0,t) + y\,g(x,1,t)\nonumber \\
&- (1-x)(1-y)\,g(0,0,t) - x(1-y)\,g(1,0,t)\nonumber \\
&- (1-x)\,y\,g(0,1,t) - xy\,g(1,1,t).
\end{align}
It is easy to check that $B$ coincides with $g$
on $\partial\Omega \times [0,T]$.
Since this boundary extension at $t=0$ generally differs from $u^0$ in the interior, we add the known correction $u^0-B(\cdot,\cdot,0)$ to impose the initial condition. Let $\varphi(x,y) = 16x(1-x)y(1-y)$
be the bubble function associated with $\Omega$.
The PINN solution is
\begin{equation}\label{eq:pinn_trial}
u_{\tilde\theta}(x,y,t) = B(x,y,t) + u^0(x,y) - B(x,y,0) + \frac{t}{T}\,\varphi(x,y)\,\Psi_{\tilde\theta}(x,y,t).
\end{equation}
One can easily check that $u_{\tilde\theta}$ satisfies the 
boundary and initial conditions exactly.
Therefore, the PINN loss function only involves the PDE residual evaluated  over a set of collocation points $\mathcal{C}$:
\begin{equation}\label{eq:pinn_loss}
J(\tilde\theta)=\frac{1}{|\mathcal{C}|}
\sum_{(x,y,t)\in\mathcal{C}}\Bigl(\partial_t u_{\tilde\theta}(x,y,t)-\Delta u_{\tilde\theta}(x,y,t)-f(x,y,t)\Bigr)^2.
\end{equation}
All derivatives in~\eqref{eq:pinn_loss} are computed by automatic differentiation. 
One expects to obtain increased accuracy as the number of collocation points, denoted by $\vert \mathcal{C}\vert$, increases. While PINN is a mesh-free method, the spatial density of collocation points yields an underlying cloud of points. We choose the spatial collocation points to be the grid nodes associated with a structured grid of size $h$, as defined in~\eqref{eq:gridnodes}.
\[
\mathcal{C}=\{(x_i,y_j,t^n):(i,j)\in\mathcal{I},\ 0\le n\le N_t\}.
\]
The cardinality of $\mathcal{C}$ is  $|\mathcal{C}|=(N-2)^2(N_t+1)$ points. For instance for $h=1/32$, there are $31{,}713$ collocation points if $\tau=h$ and $10{,}571$ collocation points if $\tau\propto h^2$. These numbers increase to $257{,}985$ if $\tau=h$ and $162{,}729$ if $\tau\propto h^2$ for the case $h=1/64$. For $h=1/128$ they are $2{,}080{,}641$ and $2{,}596{,}769$, and for $h=1/256$ with $\tau=h$, $16{,}711{,}425$. Since there is no time-discretization, the two choices of $\tau$ correspond to two different collocation sets.

We consider Adam and SOAP, each with and without a subsequent stage of the limited-memory Broyden--Fletcher--Goldfarb--Shanno method (L-BFGS)~\cite{liu1989limited} of at most $500$ iterations.  We added L-BFGS iterations to Adam and SOAP to further help decrease the PINN loss. L-BFGS starts from the first-stage iterate with the smallest loss, with learning rate $1$, $50$ stored correction pairs, and a strong Wolfe line search. It runs at most $500$ iterations and stops earlier by the default tests of PyTorch.  The setup for Adam, with or without L-BFGS, is the same as that used for NINN, except for the learning rate of $3\times 10^{-3}$ and the number of iterations $M=1500$.  The setup for SOAP includes a constant learning rate of $3\times 10^{-3}$, 
decay rates $\beta = (0.99,0.999)$, a preconditioner recomputed every $10$ iterations, and an iteration count $M=5000$.  SOAP followed by L-BFGS uses a constant learning rate $10^{-3}$, decay rates $\beta = (0.95,0.95)$, and an update every $10$ iterations for $1500$ iterations.

We first compute the $L^2$ and $L^\infty$ errors between the exact solution \eqref{eq:ex1_multiscale_trigo} and the PINN solution for different collocation sets and the two optimizers with and without L-BFGS.
Table~\ref{tab:pinn_baseline} displays the results. We observe that PINN with SOAP produces $L^2$ errors more than $100$ times smaller than those of PINN with Adam. 
Increasing the set of collocation points does not increase the accuracy of the solution.  We also display in Table~\ref{tab:pinn_baseline} the ratio of the $L^2$ PINN error and the $L^2$ FD-BE error.  Since the PINN $L^2$ errors with Adam are more or less constant, the ratios increase with the number of collocation points. The situation with SOAP is different: the ratios are significantly less than 1 for collocation sets corresponding to grid sizes $ h=1/32$ and $ 1/64$, and the ratios are larger than one on the finest grid.  In this example, using L-BFGS with Adam does not change the errors compared with those obtained with Adam alone.  The use of L-BFGS with SOAP has also some minimal impact on the accuracy of the solution. However, the achieved loss values for SOAP are typically reduced by roughly a factor of $6$ during the L-BFGS iterations; this corresponds to a relative decrease of roughly $83\%$ from the loss value at the start of the L-BFGS iterations.

\begin{table}[htbp]
  \centering%
  \caption{PINN errors at $t=T$ and ratio of the $L^2$ error to the FD-BE error, for Example~1 on the finite difference grids, with and without L-BFGS. Medians over six seeds.}
  \label{tab:pinn_baseline}
  \begin{tabular}{@{}llccccc@{}}
    \toprule
    Optimizer & $\tau$ & $h$ & $N_t$ & $L^2$ Error & $L^\infty$ Error & $L^2$/FD  \\
    \midrule
    \input{tables/pinn_rows.tex}
  \end{tabular}
\end{table}

\begin{figure}[htbp]
  \centering%
  \includegraphics[width=\textwidth]{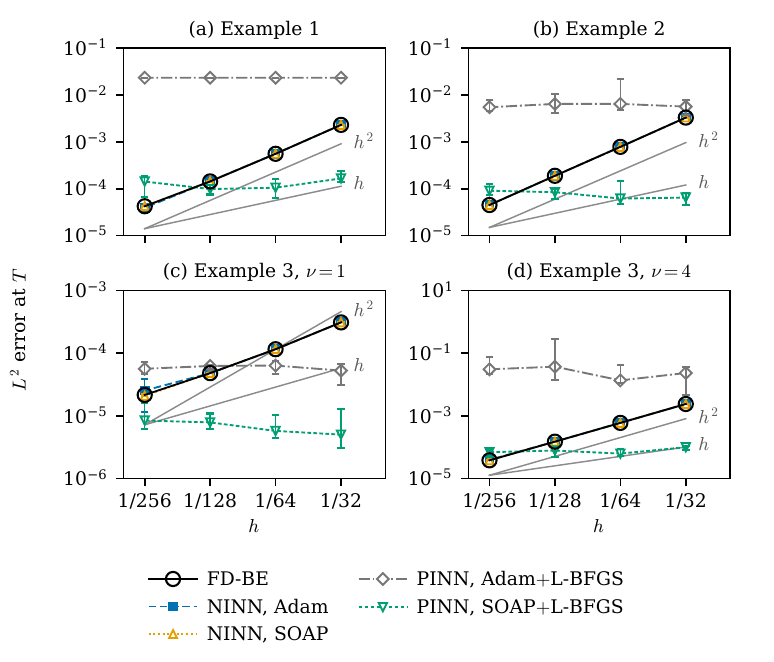}
  \caption{$L^2$ error at final time against $h$ with $\tau=h$: (a) Example~1, (b) Example~2, (c) Example~3 with $\nu=1$, (d) Example~3 with $\nu=4$. 
  For the neural-network methods, markers are medians over seeds $42$--$47$, and vertical bars span the smallest to largest errors across the seeds. The gray solid lines show $Ch^2$ and $Ch$ through one third of the FD-BE error at $h=1/256$.}
  \label{fig:convergence_tau_h}
\end{figure}

\begin{figure}[htbp]
  \centering%
  \includegraphics[width=\textwidth]{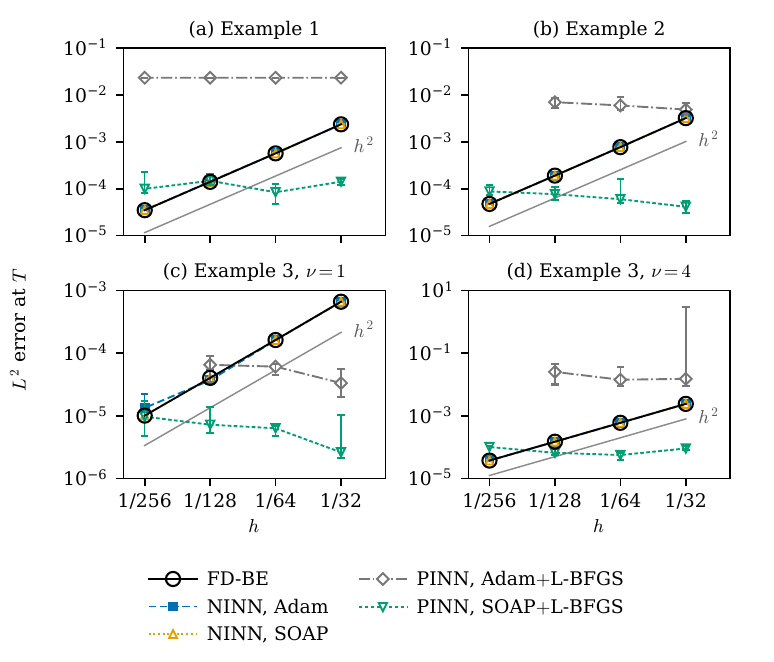}
  \caption{$L^2$ error at final time against $h$ with $\tau\approx h^2$: (a) Example~1, (b) Example~2, (c) Example~3 with $\nu=1$, (d) Example~3 with $\nu=4$. 
  For the neural-network methods, markers are medians over seeds $42$--$47$, and vertical bars span the smallest to the largest error over the seeds. The gray solid line shows $Ch^2$ through one third of the FD-BE error at $h=1/256$.}
  \label{fig:convergence_tau_h2}
\end{figure}

Next, we apply PINN to all four examples.
Fig.~\ref{fig:convergence_tau_h}  shows the plots of the $L^2$ errors at $t=T$ for the classical FD-BE method, the NINN method with Adam and SOAP, and the PINN method with Adam+L-BFGS and SOAP+L-BFGS, for $\tau=h$. For PINN, we observe that the choice of SOAP+L-BFGS yields errors that are roughly $7$ to $500$ times smaller than those obtained with Adam+L-BFGS. However, with the network size and the iteration budget fixed across meshes, PINN fails to converge as the mesh size decreases and the number of collocation points increases. When $\tau\approx h^2$, a similar conclusion can be made for PINN from Fig.~\ref{fig:convergence_tau_h2}; with the same fixed setup, it fails to converge as the grid size decreases, i.e. as the number of collocation points increases. 
This is an important contrast with NINN, which has demonstrated optimal convergence with respect to the mesh size.

\FloatBarrier
\subsection{Partial training schedules}
\label{sec:training_schedules}

The objective of this section is to study the effect of training the network at a fraction $\gamma$ of selected time steps on the accuracy and cost of the NINN solution. 
We fix the grid size $h=1/64$ and choose $N_t = 40$ ($\tau \approx h^2$). Three test cases (Examples~1 and~2, and Example~3 with $\nu=4$) are solved with the Adam and SOAP configurations described in Section~\ref{sec:method}, for various values of $\gamma$. A partial-training run performs $(40\gamma+3)M$ iterations, compared with $ 43M$ iterations for full training. This corresponds, for instance, to a reduction of $60\%$ in training iterations at $\gamma=0.35$ and $70\%$ at $\gamma=0.25$.
Simulations are run with six seeds $42$--$47$.  

Table~\ref{tab:schedules} displays the ratios (median) of the NINN $L^2$ errors to FD-BE errors, namely $\Vert u(\cdot,T) - \hat u^{N_t}\Vert_{2,h}/\Vert u(\cdot,T) - u_h^{N_t}\Vert_{2,h}$, for all five training schedules with fractions $\gamma=1, 0.75$, $0.5$, $0.35$, $0.25$ and $0.1$. Ratios close to $1$ indicate good accuracy relative to the FD-BE method. As expected, as the number of training steps decreases, accuracy declines across all five schedules.   This table shows that the method is robust in that it would be reasonable to train only for $35\%$ of the time steps when exponential growth or Chebyshev training schedules are used. For $\gamma\geq 0.35$ there is no significant difference between Adam and SOAP simulations for exponential growth, whereas for Chebyshev at $\gamma=0.35$, Adam is more accurate than SOAP. We also observe that the exponential growth schedule performs well even for a smaller fraction $\gamma=0.25$, which corresponds to a $70\%$ computational gain over the full training schedule. In that case, using Adam with partial training yields better results than using SOAP.

\begin{table}[htbp]
  \centering%
  \caption{Ratios (medians) of NINN to FD-BE errors with partial training for Adam and SOAP. Example 3 is with $\nu=4$.}
  \label{tab:schedules}
  \setlength{\tabcolsep}{3pt}
  \footnotesize
\begin{tabular}{@{}llcccccc@{}}
\toprule
    & & \multicolumn{2}{c}{Example 1} & \multicolumn{2}{c}{Example 2}  & \multicolumn{2}{c}{Example 3 } \\
    \cmidrule(lr){3-4}\cmidrule(lr){5-6}\cmidrule(l){7-8}
    $\gamma$ & Schedule & Adam & SOAP & Adam & SOAP  & Adam & SOAP \\
    \midrule
1 & Full training & 1.00  & 1.00 & 1.00  & 1.00  & 1.00 & 1.00  \\
     \addlinespace
     0.75 & Forward & 5.22  & 11 & 4.68  & 28   & 1.57 & 6.97 \\
      & Uniform & 1.00  & 1.10& 1.02 & 1.09  & 1.01 & 1.15 \\
      & Exp.\ decay & 2.05 & 3.29 & 1.30  & 3.33  & 1.10  & 2.96\\
      & Exp.\ growth & 1.00 & 1.00 & 1.00 & 1.00  & 1.00 & 1.00 \\
      & Chebyshev & 1.00  & 1.00 & 1.00 & 1.00  & 1.00 & 1.00 \\
         \addlinespace
     0.5 & Forward & 7.08 & 16 & 9.79 & 54  & 3.19 & 12 \\
      & Uniform & 1.10 & 1.66 & 1.13  & 2.25  & 1.05 & 2.17 \\
      & Exp.\ decay & 2.05  & 4.65 & 1.53 & 3.81   & 1.40 & 4.43\\
      & Exp.\ growth & 1.01 & 1.00 & 1.00 & 1.00  & 1.01 & 1.00\\
      & Chebyshev & 1.00 & 1.01 &1.00 &  1.03  & 1.02 & 1.16 \\
         \addlinespace
     0.35 & Forward & 8.48 & 57 & 13  & 419  & 4.88 & 33\\
      & Uniform & 1.37 & 2.60 & 1.40  & 2.73  & 1.24 & 3.06\\
      & Exp.\ decay & 2.53 & 5.95 & 1.48 & 5.12  & 1.97  & 5.80\\
      & Exp.\ growth & 0.99 & 0.98 & 1.01 & 1.01  & 1.01  & 1.06\\
      & Chebyshev & 1.09 & 1.57 & 1.01 & 1.18  & 1.12 &  1.96\\
          \addlinespace
     0.25 & Forward & 9.69 & 97& 23 &  $10^5$  & 7.44 & $10^3$  \\
      & Uniform & 2.01 & 3.72 & 1.70 & 4.15  & 1.86 & 4.54 \\
      & Exp.\ decay & 3.60  & 7.44 & 2.49 & 5.98  & 3.29 & 7.29 \\
      & Exp.\ growth & 1.06 & 1.26 & 1.05 & 1.29  & 1.16  & 1.84 \\
      & Chebyshev & 1.50 & 2.67 & 1.23 & 2.17  & 1.65  & 3.49 \\
          \addlinespace
     0.1 & Forward & 9.52 & 19 & 46 & 237  & 11  & 751\\
      & Uniform & 3.32  & 8.13 & 4.58 & 10  & 4.59  & 8.67\\
      & Exp.\ decay & 4.28  & 9.89 & 5.02 & 12   & 5.86  & 10\\
      & Exp.\ growth & 2.09  & 4.91 & 4.90 & 7.39  & 3.77  & 7.11\\
      & Chebyshev & 3.04  & 7.54 & 5.11 & 9.02  & 4.59 & 8.58 \\
      \toprule
\end{tabular}
\end{table}

Next, we discuss the time-to-solution for NINN compared to FD-BE. The wall-clock times are measured on GPU nodes reserved for these runs alone, with four runs executing concurrently, one per GPU, after a warm-up run and with full-training runs repeated among the partial-training runs. The four runs share the node's processors and host memory, so these times are compared only within a single sequence of runs on a single GPU.
For the grid of size $h=1/64$ with $\tau\approx h^2$, the finite difference method takes  $0.026-0.032$s for all three examples whereas NINN with Adam takes $368-394$s and NINN with SOAP takes $655-693$s if training occurs at every time step.   If partial training is done with $\gamma=0.25$, then time to solution is reduced by about $70\%$. The wall-clock times are $116-124$s for NINN with Adam, and $201-212$s for NINN with SOAP. Partial training reduces the computational time of NINN; however, it is not surprising that the classical FD-BE is several orders of magnitude faster than NINN.

\section{Conclusions}

This work formulates and analyzes a NINN method for the heat equation. A priori error bounds are derived that are optimal with respect to the time step and the mesh size under the assumption of controlled optimization error. Numerical results confirm the accuracy of the proposed method for several examples. 
A reduction in computational cost is achieved by training with a fraction of the time steps; for instance, the neural network weights are updated sparsely at early steps and densely at later steps (an exponential growth schedule). As the time to solution for NINN is much larger than the time to solution for the classical backward Euler finite difference method, future work will study the efficiency of NINN in an operator learning framework.

\backmatter
\hypersetup{bookmarksdepth=paragraph}

\phantomsection
\addcontentsline{toc}{section}{Acknowledgements}
\bmhead{Acknowledgements}

This material is based upon work supported by the Air Force Office of Scientific Research under award number FA9550-25-C-B010 in the amount of \$132,087.09.
This work was supported in part by the NOTS cluster operated by Rice University's Center for Research Computing.
G.C. acknowledges support from NDSEG and the Ken Kennedy Institute 2025/26 ExxonMobil Graduate Fellowship. 
B.R. acknowledges support from NSF 2513092, NIH 1R01CA301555-01 and the Ken Kennedy Institute. A.C. was at Rice University and is now at Google LLC.

\begin{appendices}
\renewcommand{\theHtable}{\thesection.\arabic{table}}%

\section{FD-BE errors}\label{app:fd}

The tables below give the final-time errors and the observed rates of the FD-BE method of Section~\ref{sec:fd_be_baseline}.

\begin{table}[htbp]
  \centering
  \caption{FD-BE errors at final time and  observed rates for Example 1,~\eqref{eq:ex1_multiscale_trigo}, with $\tau \propto h^2$.}
  \label{tab:fd_be_example1_quadratic}
  \begin{tabular}{@{}lccccc@{}}
    \toprule
       $h$ & $N_t$ & $L^2$ Error & $L^\infty$ Error
    & $p(L^2)$ & $p(L^\infty)$  \\
    \midrule
     $1/32$ & 10 & $2.342 \times 10^{-3}$ & $5.219 \times 10^{-3}$ & -- & -- \\
     $1/64$ & 40 & $5.640 \times 10^{-4}$ & $1.338 \times 10^{-3}$ & 2.05 & 1.96  \\
     $1/128$ & 160 & $1.397 \times 10^{-4}$ & $3.313 \times 10^{-4}$ & 2.01 & 2.01  \\
     $1/256$ & 640 & $3.484 \times 10^{-5}$ & $8.318 \times 10^{-5}$ & 2.00 & 1.99 \\
    \bottomrule
  \end{tabular}
\end{table}

\begin{table}[htbp]
  \centering
  \caption{FD-BE  errors at final time and observed rates for Example 2,~\eqref{eq:ex2_gaussian_moving}, with $\tau \propto h^2$.}
  \label{tab:fd_be_example2_quadratic}
  \begin{tabular}{@{}lccccc@{}}
    \toprule
     $h$ & $N_t$ & $L^2$ Error & $L^\infty$ Error
    & $p(L^2)$ & $p(L^\infty)$  \\
    \midrule
     $1/32$ & 10 & $3.177 \times 10^{-3}$ & $4.352 \times 10^{-2}$ & -- & --  \\
     $1/64$ & 40 & $7.653 \times 10^{-4}$ & $1.177 \times 10^{-2}$ & 2.05 & 1.89  \\
     $1/128$ & 160 & $1.897 \times 10^{-4}$ & $2.910 \times 10^{-3}$ & 2.01 & 2.02  \\
     $1/256$ & 640 & $4.731 \times 10^{-5}$ & $7.315 \times 10^{-4}$ & 2.00 & 1.99  \\
    \bottomrule
  \end{tabular}
\end{table}

\begin{table}[htbp]
  \centering
  \caption{FD-BE errors at final time and observed rates for Example 3,~\eqref{eq:ex3_sinpi_exp_omega}, with $\nu=1$ and $\tau \propto h^2$.} \label{tab:fd_be_example3_nu1_quadratic}
  \begin{tabular}{@{}lccccc@{}}
    \toprule
    $h$ & $N_t$ & $L^2$ Error & $L^\infty$ Error
    & $p(L^2)$ & $p(L^\infty)$  \\
    \midrule
     $1/32$ & 10 & $6.655 \times 10^{-4}$ & $1.331 \times 10^{-3}$ & -- & --  \\
     $1/64$ & 40 & $1.628 \times 10^{-4}$ & $3.255 \times 10^{-4}$ & 2.03 & 2.03  \\
     $1/128$ & 160 & $4.047 \times 10^{-5}$ & $8.095 \times 10^{-5}$ & 2.01 & 2.01  \\
     $1/256$ & 640 & $1.010 \times 10^{-5}$ & $2.021 \times 10^{-5}$ & 2.00 & 2.00  \\
    \bottomrule
  \end{tabular}
\end{table}

\begin{table}[htbp]
  \centering
  \caption{FD-BE  errors at final time and observed rates for Example 3,~\eqref{eq:ex3_sinpi_exp_omega}, with $\nu=4$ and $\tau \propto h^2$.}
  \label{tab:fd_be_example3_nu4_quadratic}
  \begin{tabular}{@{}lccccc@{}}
    \toprule
       $h$ & $N_t$ & $L^2$ Error & $L^\infty$ Error
    & $p(L^2)$ & $p(L^\infty)$  \\
    \midrule
     $1/32$ & 10 & $2.421 \times 10^{-3}$ & $4.842 \times 10^{-3}$ & -- & --  \\
     $1/64$ & 40 & $6.014 \times 10^{-4}$ & $1.203 \times 10^{-3}$ & 2.01 & 2.01  \\
     $1/128$ & 160 & $1.501 \times 10^{-4}$ & $3.002 \times 10^{-4}$ & 2.00 & 2.00  \\
     $1/256$ & 640 & $3.751 \times 10^{-5}$ & $7.503 \times 10^{-5}$ & 2.00 & 2.00  \\
    \bottomrule
  \end{tabular}
\end{table}

\begin{table}[htbp]
  \centering
  \caption{FD-BE errors at final time and observed rates for Example 1,~\eqref{eq:ex1_multiscale_trigo}, with $\tau = h$.}
  \label{tab:fd_be_example1_linear}
  \begin{tabular}{@{}lccccc@{}}
    \toprule
       $h$ & $N_t$ & $L^2$ Error & $L^\infty$ Error
    & $p(L^2)$ & $p(L^\infty)$  \\
    \midrule
     $1/32$ & 32 & $2.280 \times 10^{-3}$ & $4.560 \times 10^{-3}$ & -- & -- \\
     $1/64$ & 64 & $5.524 \times 10^{-4}$ & $1.201 \times 10^{-3}$ & 2.05 & 1.93 \\
     $1/128$ & 128 & $1.428 \times 10^{-4}$ & $3.540 \times 10^{-4}$ & 1.95 & 1.76  \\
     $1/256$ & 256 & $4.224 \times 10^{-5}$ & $1.169 \times 10^{-4}$ & 1.76 & 1.60  \\
    \bottomrule
  \end{tabular}
\end{table}

\begin{table}[htbp]
  \centering
  \caption{FD-BE  errors at final time and observed rates for Example 2,~\eqref{eq:ex2_gaussian_moving}, with $\tau = h$.}
  \label{tab:fd_be_example2_linear}
  \begin{tabular}{@{}lccccc@{}}
    \toprule
       $h$ & $N_t$ & $L^2$ Error & $L^\infty$ Error
    & $p(L^2)$ & $p(L^\infty)$  \\
    \midrule
     $1/32$ & 32 & $3.259 \times 10^{-3}$ & $4.501 \times 10^{-2}$ & -- & --  \\
     $1/64$ & 64 & $7.761 \times 10^{-4}$ & $1.196 \times 10^{-2}$ & 2.07 & 1.91  \\
     $1/128$ & 128 & $1.879 \times 10^{-4}$ & $2.879 \times 10^{-3}$ & 2.05 & 2.05  \\
     $1/256$ & 256 & $4.489 \times 10^{-5}$ & $6.847 \times 10^{-4}$ & 2.07 & 2.07  \\
    \bottomrule
  \end{tabular}
\end{table}

\begin{table}[htbp]
  \centering
  \caption{FD-BE  errors at final time and observed rates for Example 3,~\eqref{eq:ex3_sinpi_exp_omega}, with $\nu=1$ and $\tau = h$.}
  \label{tab:fd_be_example3_nu1_linear}
  \begin{tabular}{@{}lccccc@{}}
    \toprule
       $h$ & $N_t$ & $L^2$ Error & $L^\infty$ Error
    & $p(L^2)$ & $p(L^\infty)$  \\
    \midrule
     $1/32$ & 32 & $3.111 \times 10^{-4}$ & $6.222 \times 10^{-4}$ & -- & --  \\
     $1/64$ & 64 & $1.161 \times 10^{-4}$ & $2.321 \times 10^{-4}$ & 1.42 & 1.42  \\
     $1/128$ & 128 & $4.818 \times 10^{-5}$ & $9.636 \times 10^{-5}$ & 1.27 & 1.27  \\
     $1/256$ & 256 & $2.163 \times 10^{-5}$ & $4.326 \times 10^{-5}$ & 1.16 & 1.16  \\
    \bottomrule
  \end{tabular}
\end{table}

\begin{table}[htbp]
  \centering
  \caption{FD-BE  errors at final time and observed rates for Example 3,~\eqref{eq:ex3_sinpi_exp_omega}, with $\nu=4$ and $\tau = h$.}
  \label{tab:fd_be_example3_nu4_linear}
  \begin{tabular}{@{}lccccc@{}}
    \toprule
       $h$ & $N_t$ & $L^2$ Error & $L^\infty$ Error
    & $p(L^2)$ & $p(L^\infty)$  \\
    \midrule
     $1/32$ & 32 & $2.399 \times 10^{-3}$ & $4.799 \times 10^{-3}$ & -- & --  \\
     $1/64$ & 64 & $5.986 \times 10^{-4}$ & $1.197 \times 10^{-3}$ & 2.00 & 2.00  \\
     $1/128$ & 128 & $1.506 \times 10^{-4}$ & $3.011 \times 10^{-4}$ & 1.99 & 1.99  \\
     $1/256$ & 256 & $3.820 \times 10^{-5}$ & $7.640 \times 10^{-5}$ & 1.98 & 1.98  \\
    \bottomrule
  \end{tabular}
\end{table}

\FloatBarrier
\section{\texorpdfstring{NINN errors for Example 3 with $\nu=1$}{NINN errors}}\label{app:ninn}
\setcounter{table}{0}

\begin{table}[htbp]
  \centering%
  \caption{NINN errors at final time, observed rates and final loss for Example 3,~\eqref{eq:ex3_sinpi_exp_omega}, with $\nu=1$ and $\tau = h$. Medians over six seeds.}
  \label{tab:ninn_be_sinpi_exp_omega_linear}
  \setlength{\tabcolsep}{4.5pt}
  \begin{tabular}{@{}lcccccc@{}}
    \toprule
    $h$ & $N_t$ & $L^2$ Error & $L^\infty$ Error
    & $p(L^2)$ & $p(L^\infty)$ & Final Loss  \\
    \midrule
\input{tables/ninn_be_example3_nu1_linear_rows.tex}
  \end{tabular}
\end{table}

\begin{table}[htbp]
  \centering%
  \caption{NINN  errors at final time, observed rates and final loss for Example 3,~\eqref{eq:ex3_sinpi_exp_omega}, with $\nu=1$ and $\tau \propto h^2$. Medians over six seeds ($42$--$47$).}
  \label{tab:ninn_be_sinpi_exp_omega}
  \setlength{\tabcolsep}{4.5pt}
  \begin{tabular}{@{}lcccccc@{}}
    \toprule
    $h$ & $N_t$ & $L^2$ Error & $L^\infty$ Error
    & $p(L^2)$ & $p(L^\infty)$ & Final Loss  \\
    \midrule
    \input{tables/ninn_be_example3_nu1_quadratic_rows.tex}
  \end{tabular}
\end{table}

\FloatBarrier
\end{appendices}

\bibliography{sn-bibliography}%

\end{document}

%% file: tables/ninn_be_example1_linear_rows.tex
    Adam &&&&&& \\
     $1/32$ & 32 & $2.280 \times 10^{-3}$ & $4.568 \times 10^{-3}$ & -- & -- & $2.358 \times 10^{-4}$  \\
     $1/64$ & 64 & $5.527 \times 10^{-4}$ & $1.208 \times 10^{-3}$ & 2.04 & 1.92 & $1.237 \times 10^{-4}$  \\
     $1/128$ & 128 & $1.439 \times 10^{-4}$ & $3.615 \times 10^{-4}$ & 1.94 & 1.74 & $2.056 \times 10^{-4}$  \\
     $1/256$ & 256 & $3.917 \times 10^{-5}$ & $1.061 \times 10^{-4}$ & 1.88 & 1.77 & $5.974 \times 10^{-4}$  \\
    \midrule
    SOAP &&&&&& \\
     $1/32$ & 32 & $2.280 \times 10^{-3}$ & $4.561 \times 10^{-3}$ & -- & -- & $8.181 \times 10^{-7}$  \\
     $1/64$ & 64 & $5.524 \times 10^{-4}$ & $1.201 \times 10^{-3}$ & 2.05 & 1.93 & $2.706 \times 10^{-5}$  \\
     $1/128$ & 128 & $1.427 \times 10^{-4}$ & $3.537 \times 10^{-4}$ & 1.95 & 1.76 & $1.324 \times 10^{-4}$  \\
     $1/256$ & 256 & $4.243 \times 10^{-5}$ & $1.174 \times 10^{-4}$ & 1.75 & 1.59 & $6.495 \times 10^{-4}$  \\
    \bottomrule

%% file: tables/ninn_be_example1_quadratic_rows.tex
    Adam &&&&&& \\
     $1/32$ & 10 & $2.342 \times 10^{-3}$ & $5.225 \times 10^{-3}$ & -- & -- & $6.319 \times 10^{-3}$  \\
     $1/64$ & 40 & $5.643 \times 10^{-4}$ & $1.341 \times 10^{-3}$ & 2.05 & 1.96 & $6.261 \times 10^{-4}$  \\
     $1/128$ & 160 & $1.423 \times 10^{-4}$ & $3.504 \times 10^{-4}$ & 1.99 & 1.94 & $1.102 \times 10^{-4}$  \\
     $1/256$ & 640 & $3.464 \times 10^{-5}$ & $7.998 \times 10^{-5}$ & 2.04 & 2.13 & $5.961 \times 10^{-5}$  \\
    \midrule
    SOAP &&&&&& \\
     $1/32$ & 10 & $2.342 \times 10^{-3}$ & $5.219 \times 10^{-3}$ & -- & -- & $2.025 \times 10^{-4}$ \\
     $1/64$ & 40 & $5.640 \times 10^{-4}$ & $1.338 \times 10^{-3}$ & 2.05 & 1.96 & $1.229 \times 10^{-4}$  \\
     $1/128$ & 160 & $1.397 \times 10^{-4}$ & $3.311 \times 10^{-4}$ & 2.01 & 2.02 & $7.256 \times 10^{-5}$  \\
     $1/256$ & 640 & $3.486 \times 10^{-5}$ & $8.323 \times 10^{-5}$ & 2.00 & 1.99 & $6.406 \times 10^{-5}$  \\
    \bottomrule

%% file: tables/ninn_be_example2_linear_rows.tex
    Adam &&&&&& \\
     $1/32$ & 32 & $3.259 \times 10^{-3}$ & $4.501 \times 10^{-2}$ & -- & -- & $2.617 \times 10^{-5}$  \\
     $1/64$ & 64 & $7.757 \times 10^{-4}$ & $1.195 \times 10^{-2}$ & 2.07 & 1.91 & $6.278 \times 10^{-5}$  \\
     $1/128$ & 128 & $1.885 \times 10^{-4}$ & $2.892 \times 10^{-3}$ & 2.04 & 2.05 & $2.330 \times 10^{-5}$  \\
     $1/256$ & 256 & $4.496 \times 10^{-5}$ & $6.901 \times 10^{-4}$ & 2.07 & 2.07 & $6.919 \times 10^{-5}$  \\
    \midrule
    SOAP &&&&&& \\
     $1/32$ & 32 & $3.259 \times 10^{-3}$ & $4.501 \times 10^{-2}$ & -- & -- & $3.105 \times 10^{-5}$  \\
     $1/64$ & 64 & $7.761 \times 10^{-4}$ & $1.196 \times 10^{-2}$ & 2.07 & 1.91 & $8.985 \times 10^{-5}$  \\
     $1/128$ & 128 & $1.879 \times 10^{-4}$ & $2.879 \times 10^{-3}$ & 2.05 & 2.05 & $7.668 \times 10^{-5}$  \\
     $1/256$ & 256 & $4.490 \times 10^{-5}$ & $6.856 \times 10^{-4}$ & 2.07 & 2.07 & $6.243 \times 10^{-5}$  \\
    \bottomrule

%% file: tables/ninn_be_example2_quadratic_rows.tex
    Adam &&&&&& \\
     $1/32$ & 10 & $3.177 \times 10^{-3}$ & $4.353 \times 10^{-2}$ & -- & -- & $3.113 \times 10^{-3}$  \\
     $1/64$ & 40 & $7.651 \times 10^{-4}$ & $1.177 \times 10^{-2}$ & 2.05 & 1.89 & $3.259 \times 10^{-4}$  \\
     $1/128$ & 160 & $1.896 \times 10^{-4}$ & $2.910 \times 10^{-3}$ & 2.01 & 2.02 & $1.580 \times 10^{-5}$  \\
     $1/256$ & 640 & $4.764 \times 10^{-5}$ & $7.309 \times 10^{-4}$ & 1.99 & 1.99 & $8.324 \times 10^{-6}$  \\
    \midrule
    SOAP &&&&&& \\
     $1/32$ & 10 & $3.177 \times 10^{-3}$ & $4.352 \times 10^{-2}$ & -- & -- & $2.226 \times 10^{-3}$  \\
     $1/64$ & 40 & $7.653 \times 10^{-4}$ & $1.177 \times 10^{-2}$ & 2.05 & 1.89 & $4.240 \times 10^{-4}$  \\
     $1/128$ & 160 & $1.897 \times 10^{-4}$ & $2.910 \times 10^{-3}$ & 2.01 & 2.02 & $3.697 \times 10^{-5}$  \\
     $1/256$ & 640 & $4.731 \times 10^{-5}$ & $7.313 \times 10^{-4}$ & 2.00 & 1.99 & $4.906 \times 10^{-6}$ \\
    \bottomrule

%% file: tables/ninn_be_example3_nu4_linear_rows.tex
    Adam &&&&&& \\
     $1/32$ & 32 & $2.399 \times 10^{-3}$ & $4.800 \times 10^{-3}$ & -- & -- & $3.500 \times 10^{-5}$  \\
     $1/64$ & 64 & $5.976 \times 10^{-4}$ & $1.197 \times 10^{-3}$ & 2.01 & 2.00 & $2.278 \times 10^{-4}$  \\
     $1/128$ & 128 & $1.508 \times 10^{-4}$ & $3.042 \times 10^{-4}$ & 1.99 & 1.98 & $2.961 \times 10^{-4}$  \\
     $1/256$ & 256 & $3.948 \times 10^{-5}$ & $8.079 \times 10^{-5}$ & 1.93 & 1.91 & $4.835 \times 10^{-4}$  \\
    \midrule
    SOAP &&&&&& \\
     $1/32$ & 32 & $2.399 \times 10^{-3}$ & $4.799 \times 10^{-3}$ & -- & -- & $9.228 \times 10^{-8}$  \\
     $1/64$ & 64 & $5.986 \times 10^{-4}$ & $1.198 \times 10^{-3}$ & 2.00 & 2.00 & $3.558 \times 10^{-5}$  \\
     $1/128$ & 128 & $1.505 \times 10^{-4}$ & $3.018 \times 10^{-4}$ & 1.99 & 1.99 & $2.028 \times 10^{-4}$  \\
     $1/256$ & 256 & $3.819 \times 10^{-5}$ & $7.734 \times 10^{-5}$ & 1.98 & 1.96 & $5.746 \times 10^{-4}$  \\
    \bottomrule

%% file: tables/ninn_be_example3_nu4_quadratic_rows.tex
    Adam &&&&&& \\
     $1/32$ & 10 & $2.421 \times 10^{-3}$ & $4.849 \times 10^{-3}$ & -- & -- & $5.248 \times 10^{-3}$  \\
     $1/64$ & 40 & $6.009 \times 10^{-4}$ & $1.205 \times 10^{-3}$ & 2.01 & 2.01 & $1.453 \times 10^{-3}$  \\
     $1/128$ & 160 & $1.491 \times 10^{-4}$ & $2.996 \times 10^{-4}$ & 2.01 & 2.01 & $1.298 \times 10^{-4}$  \\
     $1/256$ & 640 & $3.772 \times 10^{-5}$ & $7.872 \times 10^{-5}$ & 1.98 & 1.93 & $4.049 \times 10^{-5}$  \\
    \midrule
    SOAP &&&&&& \\
     $1/32$ & 10 & $2.421 \times 10^{-3}$ & $4.842 \times 10^{-3}$ & -- & -- & $7.537 \times 10^{-6}$ \\
     $1/64$ & 40 & $6.014 \times 10^{-4}$ & $1.204 \times 10^{-3}$ & 2.01 & 2.01 & $1.865 \times 10^{-4}$  \\
     $1/128$ & 160 & $1.500 \times 10^{-4}$ & $3.007 \times 10^{-4}$ & 2.00 & 2.00 & $1.026 \times 10^{-4}$  \\
     $1/256$ & 640 & $3.752 \times 10^{-5}$ & $7.557 \times 10^{-5}$ & 2.00 & 1.99 & $4.292 \times 10^{-5}$ \\
    \bottomrule

%% file: tables/pinn_rows.tex
     Adam & $\tau=h$ & $1/32$ & 32 & $2.300 \times 10^{-2}$ & $4.727 \times 10^{-2}$ & 10.1  \\
     Adam & $\tau=h$ & $1/64$ & 64 & $2.301 \times 10^{-2}$ & $4.804 \times 10^{-2}$ & 41.7  \\
     Adam & $\tau=h$ & $1/128$ & 128 & $2.301 \times 10^{-2}$ & $4.870 \times 10^{-2}$ & 161.2  \\
     Adam & $\tau=h$ & $1/256$ & 256 & $2.301 \times 10^{-2}$ & $4.895 \times 10^{-2}$ & 544.8  \\
     Adam & $\tau\propto h^2$ & $1/32$ & 10 & $2.299 \times 10^{-2}$ & $4.686 \times 10^{-2}$ & 9.820  \\
     Adam & $\tau\propto h^2$ & $1/64$ & 40 & $2.300 \times 10^{-2}$ & $4.781 \times 10^{-2}$ & 40.8  \\
     Adam & $\tau\propto h^2$ & $1/128$ & 160 & $2.301 \times 10^{-2}$ & $4.886 \times 10^{-2}$ & 164.7  \\
     Adam & $\tau\propto h^2$ & $1/256$ & 640 & $2.301 \times 10^{-2}$ & $4.831 \times 10^{-2}$ & 660.3  \\
    \addlinespace
     Adam $+$ L-BFGS & $\tau=h$ & $1/32$ & 32 & $2.300 \times 10^{-2}$ & $4.727 \times 10^{-2}$ & 10.1  \\
     Adam $+$ L-BFGS & $\tau=h$ & $1/64$ & 64 & $2.301 \times 10^{-2}$ & $4.804 \times 10^{-2}$ & 41.7  \\
     Adam $+$ L-BFGS & $\tau=h$ & $1/128$ & 128 & $2.301 \times 10^{-2}$ & $4.870 \times 10^{-2}$ & 161.2  \\
     Adam $+$ L-BFGS & $\tau=h$ & $1/256$ & 256 & $2.301 \times 10^{-2}$ & $4.898 \times 10^{-2}$ & 544.8  \\
     Adam $+$ L-BFGS & $\tau\propto h^2$ & $1/32$ & 10 & $2.299 \times 10^{-2}$ & $4.686 \times 10^{-2}$ & 9.820  \\
     Adam $+$ L-BFGS & $\tau\propto h^2$ & $1/64$ & 40 & $2.300 \times 10^{-2}$ & $4.781 \times 10^{-2}$ & 40.8  \\
     Adam $+$ L-BFGS & $\tau\propto h^2$ & $1/128$ & 160 & $2.301 \times 10^{-2}$ & $4.886 \times 10^{-2}$ & 164.7  \\
     Adam $+$ L-BFGS & $\tau\propto h^2$ & $1/256$ & 640 & $2.301 \times 10^{-2}$ & $4.831 \times 10^{-2}$ & 660.3  \\
    \addlinespace
     SOAP & $\tau=h$ & $1/32$ & 32 & $1.712 \times 10^{-4}$ & $1.341 \times 10^{-3}$ & 0.075 \\
     SOAP & $\tau=h$ & $1/64$ & 64 & $9.959 \times 10^{-5}$ & $3.610 \times 10^{-4}$ & 0.180  \\
     SOAP & $\tau=h$ & $1/128$ & 128 & $1.268 \times 10^{-4}$ & $4.246 \times 10^{-4}$ & 0.888  \\
     SOAP & $\tau=h$ & $1/256$ & 256 & $1.506 \times 10^{-4}$ & $4.296 \times 10^{-4}$ & 3.565  \\
     SOAP & $\tau\propto h^2$ & $1/32$ & 10 & $1.693 \times 10^{-4}$ & $1.212 \times 10^{-3}$ & 0.072  \\
     SOAP & $\tau\propto h^2$ & $1/64$ & 40 & $1.090 \times 10^{-4}$ & $3.630 \times 10^{-4}$ & 0.193  \\
     SOAP & $\tau\propto h^2$ & $1/128$ & 160 & $1.340 \times 10^{-4}$ & $4.380 \times 10^{-4}$ & 0.959  \\
     SOAP & $\tau\propto h^2$ & $1/256$ & 640 & $1.433 \times 10^{-4}$ & $4.433 \times 10^{-4}$ & 4.112  \\
    \addlinespace
     SOAP $+$ L-BFGS & $\tau=h$ & $1/32$ & 32 & $1.652 \times 10^{-4}$ & $1.015 \times 10^{-3}$ & 0.072  \\
     SOAP $+$ L-BFGS & $\tau=h$ & $1/64$ & 64 & $1.049 \times 10^{-4}$ & $2.936 \times 10^{-4}$ & 0.190  \\
     SOAP $+$ L-BFGS & $\tau=h$ & $1/128$ & 128 & $9.816 \times 10^{-5}$ & $3.156 \times 10^{-4}$ & 0.688  \\
     SOAP $+$ L-BFGS & $\tau=h$ & $1/256$ & 256 & $1.417 \times 10^{-4}$ & $4.003 \times 10^{-4}$ & 3.355  \\
     SOAP $+$ L-BFGS & $\tau\propto h^2$ & $1/32$ & 10 & $1.409 \times 10^{-4}$ & $1.037 \times 10^{-3}$ & 0.060  \\
     SOAP $+$ L-BFGS & $\tau\propto h^2$ & $1/64$ & 40 & $8.394 \times 10^{-5}$ & $2.672 \times 10^{-4}$ & 0.149  \\
     SOAP $+$ L-BFGS & $\tau\propto h^2$ & $1/128$ & 160 & $1.472 \times 10^{-4}$ & $3.938 \times 10^{-4}$ & 1.054  \\
     SOAP $+$ L-BFGS & $\tau\propto h^2$ & $1/256$ & 640 & $9.920 \times 10^{-5}$ & $3.041 \times 10^{-4}$ & 2.847  \\
    \bottomrule

%% file: tables/ninn_be_example3_nu1_linear_rows.tex
    Adam &&&&&& \\
     $1/32$ & 32 & $3.117 \times 10^{-4}$ & $6.241 \times 10^{-4}$ & -- & -- & $4.298 \times 10^{-6}$  \\
     $1/64$ & 64 & $1.155 \times 10^{-4}$ & $2.308 \times 10^{-4}$ & 1.43 & 1.44 & $9.611 \times 10^{-6}$  \\
     $1/128$ & 128 & $4.807 \times 10^{-5}$ & $9.667 \times 10^{-5}$ & 1.26 & 1.26 & $2.672 \times 10^{-5}$  \\
     $1/256$ & 256 & $2.544 \times 10^{-5}$ & $5.163 \times 10^{-5}$ & 0.92 & 0.90 & $3.228 \times 10^{-4}$  \\
    \midrule
    SOAP &&&&&& \\
     $1/32$ & 32 & $3.111 \times 10^{-4}$ & $6.221 \times 10^{-4}$ & -- & -- & $1.800 \times 10^{-7}$  \\
     $1/64$ & 64 & $1.162 \times 10^{-4}$ & $2.329 \times 10^{-4}$ & 1.42 & 1.42 & $1.061 \times 10^{-5}$  \\
     $1/128$ & 128 & $4.853 \times 10^{-5}$ & $9.724 \times 10^{-5}$ & 1.26 & 1.26 & $4.877 \times 10^{-5}$  \\
     $1/256$ & 256 & $2.088 \times 10^{-5}$ & $4.243 \times 10^{-5}$ & 1.22 & 1.20 & $2.527 \times 10^{-4}$  \\
    \bottomrule

%% file: tables/ninn_be_example3_nu1_quadratic_rows.tex
    Adam &&&&&& \\
     $1/32$ & 10 & $6.625 \times 10^{-4}$ & $1.327 \times 10^{-3}$ & -- & -- & $1.214 \times 10^{-3}$  \\
     $1/64$ & 40 & $1.619 \times 10^{-4}$ & $3.241 \times 10^{-4}$ & 2.03 & 2.03 & $5.623 \times 10^{-5}$  \\
     $1/128$ & 160 & $3.706 \times 10^{-5}$ & $7.426 \times 10^{-5}$ & 2.13 & 2.13 & $1.570 \times 10^{-5}$  \\
     $1/256$ & 640 & $1.342 \times 10^{-5}$ & $2.729 \times 10^{-5}$ & 1.47 & 1.44 & $3.171 \times 10^{-5}$  \\
    \midrule
    SOAP &&&&&& \\
     $1/32$ & 10 & $6.655 \times 10^{-4}$ & $1.331 \times 10^{-3}$ & -- & -- & $2.284 \times 10^{-5}$  \\
     $1/64$ & 40 & $1.629 \times 10^{-4}$ & $3.258 \times 10^{-4}$ & 2.03 & 2.03 & $4.042 \times 10^{-5}$  \\
     $1/128$ & 160 & $4.041 \times 10^{-5}$ & $8.125 \times 10^{-5}$ & 2.01 & 2.00 & $2.789 \times 10^{-5}$  \\
     $1/256$ & 640 & $1.016 \times 10^{-5}$ & $2.052 \times 10^{-5}$ & 1.99 & 1.99 & $2.474 \times 10^{-5}$ \\
    \bottomrule